\documentclass[11pt]{amsart}

\usepackage{amssymb}
\usepackage{enumitem}
\usepackage{mathrsfs}
\usepackage[T1]{fontenc}

\makeatletter
\@namedef{subjclassname@2020}{%
  \textup{2020} Mathematics Subject Classification}
\makeatother

\newtheorem{theorem}{Theorem}[section]

\newtheorem{lemma}[theorem]{Lemma}
\newtheorem{problem}[theorem]{Problem}

\theoremstyle{definition}
\newtheorem{definition}[theorem]{Definition}
\newtheorem{remark}[theorem]{Remark}
\newtheorem*{definition*}{Definition}

\numberwithin{equation}{section}

\newcommand{\mc}[1]{\mathcal{#1}}
\newcommand{\mbb}[1]{\mathbb{#1}}
\newcommand{\dom}{\operatorname{dom}}
\newcommand{\ran}{\operatorname{ran}}
\newcommand{\inte}{\operatorname{int}}

\newcommand{\hht}{\operatorname{ht}}
\def\<{\left\langle}
\def\>{\right\rangle}

\newcommand{\sing}{\mc A_1}
\newcommand{\fin}{\mc A_2}

\newcommand{\closedscat}{\mc A_3}

\newcommand{\nwdo}{\mc A_4}
\newcommand{\regclosed}{\mc A_5}

\newcommand{\CC}{\mbb C}
\newcommand{\EE}{\mc E}
\newcommand{\Eone}[1]{\EE^{#1}_1}
\newcommand{\Einf}[1]{\EE^{#1}_\infty}
\newcommand{\Ecl}{\EE_{\mathrm{clop}}}
\newcommand{\clC}{\operatorname{Cl}(\CC)}
\newcommand{\cloC}{\operatorname{Clop}(\CC)}
\newcommand{\Co}[1]{[#1]}

\begin{document}

\title[Separating selective pseudocompactness in ZFC]
{Separating versions of selective pseudocompactness in ZFC}

\author[I. Juh\'asz]{Istv\'an Juh\'asz}
\address{HUN-REN Alfr{\'e}d R{\'e}nyi Institute of Mathematics}
\email{juhasz@renyi.hu}

\author[J. van Mill]{Jan van Mill}
\address{University of Amsterdam}
\email{j.vanMill@uva.nl}

\author[L. Soukup]{Lajos Soukup}
\address{HUN-REN Alfr{\'e}d R{\'e}nyi Institute of Mathematics}
\email{soukup@renyi.hu}

\author[Z. Szentmikl\'ossy]{Zolt\'an Szentmikl\'ossy}
\address{E\"otv\"os Lor\'and University, Budapest}
\email{szentmiklossyz@gmail.com}

\date{}

\begin{abstract}
Let $\mc A$ be a family of non-empty closed subsets of a space $X$.  We say
that $X$ is {\em $\mc A$-selectively pseudocompact} if, for every sequence
$\<U_n:n\in\omega\>$ of pairwise disjoint non-empty open subsets of $X$,
for all $n < \omega$ there are sets $A_n\in\mc A$ with $A_n\subseteq U_n$ such that the family
$\{A_n:n\in\omega\}$ is not locally finite, or equivalently: 
$\bigcup \<A_n:n\in\omega\>$ is not closed in $X$.  

We consider in this work seven possible choices for $\mc A$, namely all
singletons, finite sets, closed discrete sets, closed scattered
sets, closures of discrete sets, closed nowhere dense sets, and all non-empty 
closed sets in a crowded space $X$.
These yield six successive implications, ranging from selective
pseudocompactness to pseudocompactness.  We provide in ZFC six crowded 0-dimensional spaces
which show that none of these
six implications is reversible.  
\end{abstract}



\maketitle

\section{Introduction}

The class of \emph{pseudocompact} spaces was introduced by Hewitt
\cite{He48}: a completely regular space is pseudocompact if every continuous
real-valued function on it is bounded.  Marde\v{s}i\'c and Papi\'c
\cite{MaPa55} proved that, for completely regular spaces, pseudocompactness
is equivalent to feeble compactness, that is, to the requirement that every
locally finite family of non-empty open sets be finite.  Selective
pseudocompactness, introduced by Dorantes-Aldama and Shakhmatov
\cite{DoSh17}, strengthens this latter condition: a completely regular space $X$ is \emph{selectively
pseudocompact}, briefly SP, if for every sequence $\<U_n:n\in\omega\>$ of
pairwise disjoint non-empty open subsets of $X$, one can choose points $x_n\in U_n$
so that $\{x_n:n\in\omega\}$ has an accumulation point.

Motivated by the fact that {\em sequential} pseudocompact spaces
are selectively pseudocompact,  three of the present authors studied in \cite{JuSoSz}
the question if this statement also holds if sequential is weakened to {\em countably tight}.
They even considered this question for
a hierarchy of properties between selective  pseudocompactness and pseudocompactness obtained
by allowing the selection of increasingly larger closed sets in place of
points.
Using the continuum hypothesis they
constructed countably tight
zero-dimensional Hausdorff examples that separate every two of these
successive properties.

In this paper we show that if we omit the countable tightness requirement then
the same separation results, as well as two others, can
be obtained in ZFC.
The question if these ZFC separating results hold in the countably tight case remains wide open.

\begin{definition}\label{df:A-SP}
Let $X$ be a topological space and let $\mc A$ be a family of non-empty
closed subsets of $X$.  The space $X$ is \emph{$\mc A$-selectively
pseudocompact}, or in short: \emph{$\mc A$-SP}, if for every sequence
$\<U_n:n\in\omega\>$ of pairwise disjoint non-empty open subsets of $X$ there
are $A_n\in\mc A$ such that $A_n\subseteq U_n$ for all $n$ and the family
$\{A_n:n\in\omega\}$ is not locally finite.
\end{definition}

Let us point out that such a family $\{A_n:n\in\omega\}$ of closed choices is locally finite
iff $\bigcup \{A_n:n\in\omega\}$ is closed in $X$.

We now recall the selection classes that were considered in \cite{JuSoSz}. For any Tychonoff space $X$ we put
\begin{align*}
 \sing(X)&=[X]^1,\\
 \fin(X)&=[X]^{<\omega}\setminus\{\emptyset\},\\
 \closedscat(X)&=\{F\subseteq X:F\ne\emptyset,
                         F\text{ is closed and scattered}\},\\
 \nwdo(X)&=\{F\subseteq X:F\ne\emptyset,
                         F\text{ is closed and nowhere dense}\},\\
 \regclosed(X)&=\{F\subseteq X:F\ne\emptyset,
                         F\text{ is closed}\}.
\end{align*}

For simplicity, we say that $X$ is $\mc A_i$-SP if it is $\mc A_i(X)$-SP.
Clearly, $\mc A_1$-SP is precisely SP.  Moreover,
$\mc A_5$-SP is equivalent to pseudocompactness.
It is also obvious that if we expect $\mc A$-SP to be strictly stronger than
pseudocompactness then $\mc A$ has to consist of nowhere dense closed sets.

We clearly have that
\[
 \mc A_1\text{-SP}\Longrightarrow
 \mc A_2\text{-SP}\Longrightarrow
 \mc A_3\text{-SP}\Longrightarrow
 \mc A_4\text{-SP}\Longrightarrow
 \mc A_5\text{-SP}.
\]

By the next result none of the above implications can be reversed.

\begin{theorem}\label{tm:main-result}
For each $j\in\{1,2,3,4\}$ there is, in ZFC, a
zero-dimensional Tychonoff space which is $\mc A_{j+1}$-SP but not
$\mc A_j$-SP.
\end{theorem}

To prove Theorem~\ref{tm:main-result}, in Sections~2 and 3 we develop a general
method that produces separating spaces from what we call
size functions that in some sense "measure" the closed subsets of the Cantor set $\CC$.
This is natural because all four separating examples will be spaces that
contain $\omega\times\CC$, i.e. the topological sum of $\omega$-many copies of $\CC$,
as a dense open subspace.

Theorem~\ref{tm:main-zfc-construction}
gives the construction based on a given size function, while  in section~3 we
present the four appropriate size
functions and Theorem~\ref{tm:separation} yields the
spaces that separate the four successive pairs of SP-properties.

In sections 4 and 5 we consider
two additional selection classes that, for crowded spaces, fit naturally into this picture: one
between $\mc A_2$ and $\mc A_3$, and the other between $\mc A_3$ and
$\mc A_4$. We then refine Theorem~\ref{tm:main-result} by showing, again in ZFC,
that both properties lie strictly between their corresponding "neighbors".

\bigskip

\section{The general construction from a size function}

Let  $\clC$ denote the family of all closed
subsets of the Cantor set $\CC$, and let $\cloC$ be the family of its clopen subsets.  Put
\begin{multline*}
\EE=\{e:e\text{ is a function},\ \dom(e)\in[\omega]^\omega,\\
       \text{and }\emptyset\ne e(n)\in\clC
       \text{ for every }n\in\dom(e)\}.
\end{multline*}
We also put
\[
   \Ecl=\{o\in\EE:\ran(o)\subseteq\cloC\}.
\]
For $f,g\in\EE$, write $f\sqsubseteq g$ if
\[
   \dom(f)\subseteq\dom(g)
   \quad\text{and}\quad
   f(n)\subseteq g(n)\quad\text{ for all }n\in\dom(f).
\]

Every $e\in\EE$ codes a non-compact closed subset $[e]$ of $\omega\times\CC$ by
\[
   \Co e=\bigcup\{\{n\}\times e(n):n\in\dom(e)\}.
\]

\begin{definition}\label{df:mu}
$\mu:\clC\to\omega\cup\{\infty\}$ is a \emph{size function} if
it is monotone, subadditive, and satisfies the following three conditions:
\begin{enumerate}[label=\upshape(\alph*), leftmargin=*]
\item $\mu(\emptyset)=0$ and $\mu(\{x\}) = 1$ for every $x \in \CC$;
\item\label{cond:clopen-large}
      $\mu(U)=\infty$ for every non-empty $U\in\cloC$;
\item\label{cond:separation}
      if $G,H\in\clC$ and  $\,\mu(G)=1<\mu(H) > k$
      then there is  $U\in\cloC$ such that
      \[
         G\subseteq U\quad\text{and}\quad\mu(H\setminus U)\ge k.
      \]
\end{enumerate}

Given a size function $\mu$, we put
\[
   \Eone{\mu}=\{g\in\EE:\mu(g(n))=1
      \text{ for every }n\in\dom(g)\}
\]
and
\[
   \Einf{\mu}=\left\{h\in\EE:
      \lim_{n\in\dom(h)}\mu(h(n))=\infty\right\}.
\]
\end{definition}

\begin{definition}\label{df:musp}
For a size function $\mu$ we say that $X$ is a {\em $\mu$-space}
if
\begin{enumerate}[label=\upshape(\arabic*), leftmargin=*]
\item $\omega\times\CC \subset X \subset \beta(\omega\times\CC)$;
\item\label{en:small-avoided}
      $[g]$ is closed in $X$
      for every $g\in\Eone{\mu}$;
\item\label{en:large-accumulates}
      $[h]$ is not closed in $X$
      for every $h\in\Einf{\mu}$.
\end{enumerate}
\end{definition}
Of course, here $X$ carries the subspace topology it inherits in $\beta(\omega\times\CC)$,
the \v Cech--Stone compactification of $\omega\times\CC$.
Since $\omega\times\CC$ is locally compact and strongly zero-dimensional, every
$\mu$-space $X$ is zero-dimensional and Tychonoff; moreover, $\omega\times\CC$ is a dense open
subspace of $X$. Also, $[h]$ is not closed in $X$ iff it has an accumulation point in
$X \setminus (\omega\times\CC) = X \cap (\omega\times\CC)^*$.

We may now formulate the main result of this section.

\begin{theorem}\label{tm:main-zfc-construction}
For every size function $\mu$ there exists a $\mu$-space.
\end{theorem}

Fix a size function $\mu$ for the remainder of this section.
The following two lemmas will lead us to the proof of Theorem \ref{tm:main-zfc-construction}.

\begin{lemma}\label{lm:one-step}
Suppose that $H\in\clC$ and $\mu(H)\ge r+k$ with $r,k\in\omega$. Then
to every $G\in \clC$ with $\mu(G)=1$ we can assign
$B^G\in\cloC$ so that $G\subseteq B^G$; moreover, for any $r$-term sequence
$G_0,\dots,G_{r-1}\in\clC$ satisfying $\mu(G_i)=1$ for all $i < r$ we have
\[
   \mu\left(H\setminus\bigcup_{i<r}B^{G_i}\right)\ge k.
\]
\end{lemma}

\begin{proof}
The case $r=0$ is immediate, so assume $r>0$.  Let
$\{C_i:i<\omega\}$ be an enumeration of $\cloC$ in which every clopen set
occurs infinitely often.  For any finite $I\subseteq\omega$ we write
$C_I=\bigcup_{i\in I}C_i$.

For every closed $G\subseteq\CC$ with $\mu(G)=1$ we recursively define a
sequence of natural numbers
\[
   j(G,0)<\dots<j(G,r-1)
\]
as follows.
We choose $j(G,0)$ so that
\[
   G\subseteq C_{j(G,0)}
   \quad\text{and}\quad
   \mu(H\setminus C_{j(G,0)})\ge r+k-1.
\]
Condition (c) of Definition \ref{df:mu} gives such a clopen set when $r+k-1>0$,
while if $r+k-1=0$ then any clopen set containing $G$ works.

Now suppose that $0<m<r$ and $j(G,0)<\dots<j(G,m-1)$ have been chosen.  Then
\[
 \mc H(G,m)=\{H\setminus C_I:I\in[j(G,m-1)+1]^{\le m}
             \text{ and }\mu(H\setminus C_I)\ge r+k-m\}
\]
is a finite family.  For each $H'\in\mc H(G,m)$ condition (c) of
Definition \ref{df:mu}  gives a clopen $C^{H'}\supseteq G$ such that
\[
   \mu(H'\setminus C^{H'})\ge r+k-m-1.
\]
(If $\mu(H\setminus C_I) = 0$ then any clopen neighborhood of $G$ works.)

Let $U(G,m) = \bigcap \{ C^{H'} : H' \in \mc H(G,m)\}$. ($U(G,m) = \CC$
if $\mc H(G,m)$ is empty).  As every clopen
set occurs infinitely often in the enumeration, we can choose
$j(G,m)>j(G,m-1)$ so that $C_{j(G,m)} = U(G,m)$.  Finally, we set
\[
   B^G=\bigcap_{m<r}C_{j(G,m)}.
\]

Now let $G_0,\dots,G_{r-1}\in\clC$ with $\mu(G_i)=1$ for all $i < r$. By reordering them if necessary, we may assume that

\[
   j(G_m,m)=\min\{j(G_i,m):m\le i<r\}
\]
for every $m<r$.

We then prove by induction that
\[
   \mu\left(H\setminus
      \bigcup_{i<m}C_{j(G_i,i)}\right)\ge r+k-m
\]
holds for every $m \le r$.
For $m=0$ this is our hypothesis, and so the choice of $j(G_0,0)$
gives the first step.  If $0<m<r$, then
\[
 H\setminus\bigcup_{i<m}C_{j(G_i,i)}\in\mc H(G_m,m),
\]
because
$j(G_i,i)\le j(G_m,i)\le j(G_m,m-1)$ whenever $i<m$.
The choice of $j(G_m,m)$ now ensures the $m$th step of the induction.  Finally, for $m=r$ we obtain
\[
   \mu\left(H\setminus
      \bigcup_{i<r}C_{j(G_i,i)}\right)\ge k.
\]
But $B^{G_i}\subseteq C_{j(G_i,i)}$ for all $i < r$, hence the monotonicity of $\mu$
completes the proof.
\end{proof}

\begin{lemma}\label{lm:key}
Fix $h\in\Einf{\mu}$. Then for each $g\in\Eone{\mu}$ we can choose
$o_g\in\Ecl$ with $g\sqsubseteq o_g$ so that for every finite
$\{g_0,\dots,g_{r-1}\}\subseteq\Eone{\mu}$ there is an
$h'\in\Einf{\mu}$ satisfying
\[
   \Co{h'}\subseteq
   \Co h\setminus\bigcup_{\ell<r}\Co{o_{g_\ell}}.
\]
\end{lemma}

\begin{proof}
By the definition of $\Einf{\mu}$, we may assume without loss of generality that
for every $i \in \dom(h)$ we may choose
positive integers $r_i,k_i$ such that
\[
   r_i\longrightarrow\infty,\qquad k_i\longrightarrow\infty,\qquad
   r_i+k_i\le\mu(h(i)).
\]
For every $i \in \dom(h)$ apply Lemma~\ref{lm:one-step} to $H=h(i)$,
$r=r_i$, and $k=k_i$ to obtain the clopen sets $B_i^G$ for all
$G\in\clC$ with $\mu(G)=1$.

For $g\in\Eone{\mu}$ we define $o_g\in\Ecl$ with $\dom(o_g) = \dom(g)$ as follows.  If
$i\in\dom(g)\cap\dom(h)$ then we let $o_g(i)=B_i^{g(i)}$. For
$i\in\dom(g)\setminus\dom(h)$ we choose as $o_g(i)$ any clopen neighborhood  of
$g(i)$. Clearly, then $g\sqsubseteq o_g$.

Given $g_0,\dots,g_{r-1}\in\Eone{\mu}$, we define $h'$ as follows. We let
\[
  \dom(h') = \{i\in\dom(h):r\le r_i\}
\]
and for any $i \in \dom(h')$
\[
 h'(i)=h(i)\setminus
       \bigcup\{o_{g_\ell}(i):\ell<r,\ i\in\dom(g_\ell)\}.
\]
Then  $\mu(h'(i))\ge k_i$ for all $i \in \dom(h')$,  hence we have both
$h'\in\Einf{\mu}$ and $ \Co{h'}\subseteq
   \Co h\setminus\bigcup_{\ell<r}\Co{o_{g_\ell}}$.
\end{proof}

\begin{proof}[Proof of Theorem~\ref{tm:main-zfc-construction}]
We claim that the subspace
\[
X= \beta (\omega\times\CC) \setminus
   \bigcup \big\{\overline{\Co g} \setminus \Co{g} : g\in\Eone{\mu}\big\}
\]
of  $\beta (\omega\times\CC)$ is a $\mu$-space.
The closures, of course, are taken in $\beta (\omega\times\CC)$.

Conditions (1) and (2) of Definition \ref{df:musp} are then trivially satisfied,
so it remains to verify (3). To do that, fix
$h\in\Einf{\mu}$ and choose $\{o_g:g\in\Eone{\mu}\}$ as in
Lemma~\ref{lm:key}.  For every $g\in\Eone{\mu}$ the set $\Co{o_g}$ is
clopen in $\omega\times\CC$, and so
its closure in $\beta(\omega\times\CC)$ is clopen as well because $\omega\times\CC$ is strongly 0-dimensional.

For any $\mc F\in[\Eone{\mu}]^{<\omega}$ Lemma~\ref{lm:key} provides
$h'\in\Einf{\mu}$ such that
\[
   \Co{h'}\subseteq\Co h\setminus
                    \bigcup_{g\in\mc F}\Co{o_g}.
\]
Since $\Co{h'}$ is not compact we have $\overline{[h']} \cap (\omega\times\CC)^* \ne \emptyset$;
moreover,  $\overline{[h']} \cap \overline{\Co{o_g}} = \emptyset$ for every
$g\in\mc F$.  This implies that the family
\[
 \{(\omega\times\CC)^*\}\cup
 \{\overline{\Co h} \setminus\overline{\Co{o_g}} :
       g\in\Eone{\mu}\}
\]
of closed subsets of $\beta(\omega\times\CC)$
has the finite-intersection property. So, by compactness there is a point
\[
 p\in (\omega\times\CC)^* \cap \overline{\Co h}
       \setminus\bigcup_{g\in\Eone{\mu}}
                       \overline{\Co{o_g}}.
\]
Since $\Co g\subseteq\Co{o_g}$ for all $g\in\Eone{\mu}$, we have
$$p \in \overline{\Co h} \cap X \cap (\omega\times\CC)^* = (\overline{[h]} \setminus [h]) \cap X\,,$$
hence $p$ witnesses that $\Co h$ is not closed in $X$.
Thus $X$ is indeed a $\mu$-space.
\end{proof}

\medskip

\section{The appropriate size functions}

In this section we present for each $i \in\{1,2,3,4\}$
a size function $\mu_i$ such that any $\mu_i$-space is $\mc A_{i+1}$-SP but not
$\mc A_i$-SP.

\begin{definition}\label{df:mu-i}
For $i\in\{1,2,3,4\}$ we define
$\mu_i:\clC\to\omega\cup\{\infty\}$ by $\mu_i(\emptyset)=0$ and, for
non-empty $H\in\clC$, by
\[
\mu_1(H)=
\begin{cases}
|H|,&H\text{ is finite},\\
\infty,&H\text{ is infinite};
\end{cases}
\]
\[
\mu_2(H)=
\begin{cases}
\hht(H),&H\text{ is scattered and }\hht(H)<\omega,\\
\infty,&\text{otherwise};
\end{cases}
\]
where $\hht(H)$ denotes the scattered height of $H$;
\[
\mu_3(H)=
\begin{cases}
1,&H\text{ is scattered},\\
\infty,&H\text{ is not scattered};
\end{cases}
\]
\[
\mu_4(H)=
\begin{cases}
1,&\inte(H)=\emptyset,\\
\infty,&\inte(H)\ne\emptyset.
\end{cases}
\]
\end{definition}

The next lemma records the properties of the functions $\mu_i$ that we need.

\begin{lemma}\label{lm:mu-i}
For each $i\in\{1,2,3,4\}$:
\begin{enumerate}[label=\upshape(\alph*), leftmargin=*]
\item $\mu_i$ is monotone and subadditive, $\mu_i(\emptyset)=0$, and
      $\mu_i(H)\ge1$ whenever $H\ne\emptyset$;
\item $\mu_i(U)=\infty$ for every non-empty $U\in\cloC$;
\item $\mu_i(G)=1$ for every $G\in\mc A_i(\CC)$;
\item if $U\in\cloC$ is non-empty and $m<\omega$, then there is
      $H\in\mc A_{i+1}(\CC)$ such that
      $H\subseteq U$ and $\mu_i(H)\ge m$; when $i=4$, $H$ may be chosen
      clopen;
\item $\mu_i$ satisfies condition (c) of
      Definition \ref{df:mu} of a size function.
\end{enumerate}
\end{lemma}

\begin{proof}
Parts (a)--(d) easily follow from the definitions of the $\mu_i$'s and standard
properties of the Cantor set.

To prove (e),  let $G,H\in\clC$ with
$\mu_i(G)=1<\mu_i(H) > k$.  If $k=0$ we may take $U=\CC$.
So, assume from now on that $k>0$.

For $i=1$ we have $|H \setminus G| \ge k$ because $G$ is a singleton. We may then choose a
$k$-element set $F\subseteq H\setminus G$ and a clopen neighborhood $U$ of
$G$ disjoint from $F$.  Then $\mu_1(H\setminus U)\ge k$.

If $i=2$ then $\mu_2(G) = \hht(G) = 1$ implies that $G$ is finite; moreover, $\mu_2(H) > k$
implies that there is a closed scattered $K \subset H$ with $\hht(K) = k + 1$.
It is clear that then there is a closed scattered $K' \subset K \setminus G$ with $\hht(K') = k$.
Thus, any clopen $U$ containing $G$ and missing $K'$ will work.

For $i=3$, the closed set $G$ is scattered, whereas $H$ is not.
Thus $G$ is countable and $|H| = \mathfrak{c}$.  By the
Cantor--Bendixson theorem $H$ contains a non-empty perfect set $P$.  Since
$P$ is not contained in $G$, we may choose a clopen $W$ disjoint from $G$ such that
$P\cap W\ne\emptyset$.  Then $H\cap W \supset P \cap W$ is not scattered,  hence for
$U=\CC\setminus W$, we obtain $\mu_3(H\setminus U)=\infty$.

Finally, if $i=4$ then $G$ is nowhere dense and $H$ has non-empty interior.
Then for a non-empty clopen $W\subseteq\inte(H)\setminus G$ and
$U=\CC\setminus W$ we get $\mu_4(H\setminus U)=\infty$.
\end{proof}

\begin{theorem}\label{tm:separation}
For each $i\in\{1,2,3,4\}$, every ${\mu_i}$-space $X_i$ is
$\mc A_{i+1}$-SP but not $\mc A_i$-SP.
\end{theorem}

\begin{proof}
We first show that
the disjoint family $\big\{\{n\} \times \CC : n \in \omega\big\}$ of
open subsets of $X_i$ witnesses that $X_i$ is not $\mc A_i$-SP.
To see this, we pick for each $n \in \omega$ a non-empty
$G_n \in \mc A_i(X_i)$ with $G_n \subset \{n\} \times \CC$. Clearly, for all $n \in \omega$
we have $G_n = \{n\} \times G'_n$ with
$G'_n \in \mc A_i(\CC)$. Hence if we define the function $g$
with $\dom(g) = \omega$ and $g(n) = G'_n$ for all $n \in \omega$ then $g\in\Eone{\mu_i}$.
But then condition (2) of Definition \ref{df:musp} implies that
$[g] = \bigcup \{G_n : n \in \omega\}$ is indeed closed in $X_i$.

To show that $X_i$ is
$\mc A_{i+1}$-SP, let $\<U_j:j<\omega\>$ be pairwise disjoint non-empty open subsets of
$X_i$.  For all $j < \omega$ we may then choose $n_j<\omega$ and
a non-empty clopen $W_j\subseteq\CC$ such that
\[
   \{n_j\}\times W_j\subseteq U_j.
\]

First suppose that for some $n<\omega$ the set $J = \{j : n_j=n\}$ is
infinite. Then $\{W_j : j \in J\}$ is a disjoint
family of clopen subsets of $\CC$, hence if $A_j$ is any non-empty closed
subset of $W_j$ for $j \in J$ then, by compactness,
$\bigcup \{A_j : j \in J\}$ is not closed in $\CC$. This clearly implies
that $\<U_j:j<\omega\>$ satisfies the condition required for $X_i$ to be 
$\mc A_{i+1}$-SP for all $i\in\{1,2,3,4\}$.

If, on the other hand, $\{j : n_j=n\}$ is finite for all $n \in \omega$,
then there is an infinite set $J\subseteq\omega$ such
that the integers $n_j$ for $j\in J$ are pairwise distinct.  By
Lemma~\ref{lm:mu-i}(d) we may choose
$H_j\in\mc A_{i+1}(\CC)$ with $H_j\subseteq W_j$ and
$\mu_i(H_j)\ge j$
for every $j\in J$.  When $i=4$ we may just choose $H_j = W_j$.
Now define $h\in\EE$ by
$\dom(h)=\{n_j:j\in J\}$  and $h(n_j)=H_j$ for $j \in J$.
Clearly, then $h\in\Einf{\mu_i}$, so, by condition~(3) in the definition of
${\mu_i}$-spaces, $[h]$ is not closed in $X_i$, i.e. $[h]$ has an accumulation point
in $X_i \setminus (\omega \times \CC)$. This means that $X_i$ is indeed
$\mc A_{i+1}$-SP.
\end{proof}

Clearly, Theorem~\ref{tm:main-result} from the introduction is an immediate
consequence of Theorem \ref{tm:separation}.

\begin{remark}
The $\mu_i$-spaces produced above are generally very far from being countably tight.
\end{remark}

\section{Between $\mc A_{2}$-SP and $\mc A_{3}$-SP}

For any crowded space $X$ we let

\begin{align*}
 \mc A_{2.5}(X)&=\{D\subseteq X:D\ne\emptyset,
                         D\text{ is closed and discrete in }X\}.
\end{align*}

Clearly, we then have  $$\mc A_{2}(X) \subset \mc A_{2.5}(X) \subset \mc A_{3}(X).$$
This, in turn, implies that $$\mc A_2\text{-SP}\Longrightarrow
 \mc A_{2.5}\text{-SP}\Longrightarrow
 \mc A_3\text{-SP}.$$

\begin{theorem}
Neither of these two implications can be reversed.
\end{theorem}

\begin{proof}
First we note that our example $X_2$ in Theorem \ref{tm:separation}, which separated
$\mc A_2$-SP from $\mc A_3$-SP, also separates  $\mc A_{2.5}$-SP from $\mc A_3$-SP.
This is because the disjoint family $\big\{\{n\} \times \CC : n \in \omega\big\}$ of
open subsets of $X_2$ witnessing that $X_2$ is not $\mc A_2$-SP also
witnesses that $X_2$ is not $\mc A_{2.5}$-SP. Indeed, this is immediate because
any closed and discrete subset of  $\CC$ is finite.

We need more work to separate $\mc A_2$-SP from $\mc A_{2.5}$-SP.  We first
present a lemma that will be used in our construction.

\begin{lemma}\label{lm:closed-filterbase}
Let $\{X_n : n < \omega\}$ be disjoint spaces and
\[
   X=\bigoplus_{n<\omega}X_n
\]
be their topological sum.
Assume, moreover, that
$f_n:X_n\to(\omega+1)^n$ is a continuous surjection for each $n<\omega$.
Let $\mc G$ denote the family of those $G\subset X$ for which $G\cap X_n$ is finite for every
$n<\omega$.
Then there is a closed
filter base $\mc F$ on $X$
such that for every $G \in \mc G$ there is $F \in \mc F$ with $G \cap F = \emptyset$.
\end{lemma}

\begin{proof}
Let
\[
   Y=\bigoplus_{n<\omega}(\omega+1)^n,
\]
and for $i<n < \omega$ let $\pi_i^n$ be the projection of $(\omega + 1)^n$ onto its
$i$th factor.  For every $r \in \omega^n$ the set $H_r = \bigcup_{i<n}(\pi_i^n)^{-1}(r_i)$
consists of those $q \in (\omega+1)^n$ for which $q_i = r_i$ for some $i < n$.
Clearly, $H_r$ is closed in $(\omega+1)^n$.
Note that here we only take $r \in \omega^n$!

We make two simple observations about these sets $H_r$. First, if $R \subset \omega^n$ with
$|R| \le n$ then $\bigcap_{r \in R} H_r \ne \emptyset$. Second, for every finite subset
$A$ of $(\omega+1)^n$ there is $r \in \omega^n$ such that $A \cap H_r = \emptyset$.

Now, for every choice
\[
   s=\<s(n):n<\omega\>\in
      \prod_{n<\omega}\omega^n,
\]
we put
\[
 C_s=\bigcup_{n<\omega}
      H_{s(n)}.
\]

Clearly, each $C_s$ is closed in $Y$, and we claim that the family $\mc C$
of all their finite intersections
forms a closed filter base in $Y$.  Indeed, by our first observation,
the intersection of any finite collection
of the $C_s$'s meets $(\omega + 1)^n$ for all large enough $n < \omega$,
hence it is infinite.

Let $f:X\to Y$ be induced by the maps $f_n$, i.e. $f = \bigcup_{n < \omega}f_n$.  Then
$\mc F = \{f^{-1}(C) : C \in \mc C\}$
is a closed filter base in $X$. Moreover, if $G \in \mc G$ then,
by our second observation,
for each $n$ we may choose $s(n) \in \omega^n$ such that
$H_{s(n)} \cap f_n(G\cap X_n) = \emptyset$.  Then
$f^{-1}(C_s)\cap G=\emptyset$.
\end{proof}

We need a few standard facts about remote points.  For a space
$T$, write $T^*=\beta T\setminus T$.  A point $p\in T^*$ is \emph{remote}
if
\[
   p\notin\overline N^{\,\beta T}
      \qquad\text{for every nowhere dense }N\subseteq T.
\]
For background on remote points and their use in related constructions, see
\cite{vDouwen81} and \cite{vDouwenMill83}.
A space is called \emph{nodec} if every nowhere dense subset of it is closed, and hence also
discrete.

We now fix a countable crowded extremally disconnected nodec space $E$ of
countable $\pi$-weight.  Such spaces are constructed in
\cite{vDouwen93} and \cite{vanMillMills80}.

Since $E$ is 0-dimensional and normal, $\beta E$ is 0-dimensional as well.
As $E$ is nowhere locally
compact, its
set $\rho(E)$ of remote points is dense in $\beta E$ by
\cite[Theorem~4.4]{vDouwen81}.  Put
\[
   P=E\cup\rho(E),\qquad Q=\beta E\setminus P.
\]
We claim that $Q$ is also dense in $\beta E$, i.e.
every non-empty clopen subset $U$ of $\beta E$ meets $Q$.
Indeed,
$U\cap E$ contains an infinite closed discrete set $D$.  Clearly, then

\[
   \emptyset\ne \overline D^{\,\beta E} \setminus D\subseteq U\cap Q.
\]

\begin{lemma}\label{lm:P-SP}
No $A \in [\rho(E)]^\omega$ is closed in $P$.
\end{lemma}

\begin{proof}
This is obvious if
$\overline{A}^{\,\beta E}$ meets $E$. So, assume that
$\overline{A}^{\,\beta E} \subset E^*$.
But by \cite[Theorem~11.2]{vDouwen81}, the closure in $E^*$ of any
countable set of remote points consists of remote points, i.e. $\overline{A}^{\,\beta E} \subset \rho(E)$.
Hence again we get that $A$ is not closed in $P$.
\end{proof}

Let $Z=\omega\times\beta E$, considered as the topological sum of its
compact summands $\{n\} \times \beta E$. We shall now define a subspace $X$ of $\beta Z$,
that will separate
$\mc A_{2.5}$-SP from $\mc A_{2}$-SP.
First we let $$\mc S = \{S\subseteq\omega\times P : \forall n < \omega\, (|S\cap(\{n\}\times P)| < \omega)\}.$$
Then we put $$X = (\omega\times P) \cup Z^* \setminus \bigcup \{\overline S^{\,\beta Z} : S \in \mc S\}.$$
Thus $\omega\times P$ is a dense open subspace of $X$.

Let $\{U_j:j<\omega\}$ be pairwise disjoint non-empty clopen subsets of $X$.
If for some $n < \omega$ infinitely many of them meet $\{n\}\times P$, then
Lemma~\ref{lm:P-SP} provides even singleton selections from them whose union is not closed in $X$.

We may therefore assume to have an infinite set $J \subset \omega$ and
strictly increasing  $m_j$'s such that $U_j \cap \{m_j\}\times P \ne \emptyset$
for all $j \in J$.   As was shown in
Lemma~\ref{lm:P-SP}, we may choose for each $j \in J$ an infinite closed discrete set
$D_j\subseteq\{m_j\}\times E$ so that $D_j\subseteq U_j$ and
\[
 \overline{D_j}^{\,\{m_j\}\times\beta E}\setminus D_j
       \subseteq\{m_j\}\times Q.
\]
Note that then $D_j$ is closed and discrete in $X$ as well.
Also, as $D_j$ is $C^*$-embedded in $E$, we have
$\overline{D_j}^{\,\{m_j\}\times\beta E}=\beta D_j \approx \beta \omega$.

We may choose continuous surjections
$f_j:\beta D_j\to(\omega+1)^j$ for $j \in J$ and apply
Lemma~\ref{lm:closed-filterbase} to obtain an appropriate closed filter base $\mc F$ on
\[
   W=\bigoplus_{j \in J}\beta D_j\subseteq Z.
\]
Compactness gives
\[
   x\in\bigcap_{F\in\mc F}\overline F^{\,\beta Z}.
\]
Then $\mc F$ escapes every compact summand $\{n\} \times {\beta}E$, so $x\in Z^*$.
Each member of $\mc F$ meets $D_j$ for all but finitely many $j \in J$, hence $x$ is an
accumulation point of $D = \bigcup_{j \in J}D_j$.

We claim that $x\in X$.  Let $S \in \mc S$ and
write
\[
 A=S\setminus W,\qquad B=S\cap W.
\]
The sets $A$ and $D$ are countable and satisfy
\[
 \overline A^{\,\beta Z}\cap D=\emptyset
   =A\cap\overline D^{\,\beta Z}.
\]
Since $\beta Z$ is extremally disconnected, Frolík's Lemma 1 from \cite{Fr} yields
$\overline A^{\,\beta Z}\cap\overline D^{\,\beta Z}=\emptyset$; hence
$x\notin\overline A^{\,\beta Z}$.  By
Lemma~\ref{lm:closed-filterbase}, choose $F\in\mc F$ with $F\cap B=\emptyset$.
The space $W$ is normal and $C^*$-embedded in $Z$, so $F$ and $B$ have
disjoint closures in $\beta Z$.  Thus
$x\notin\overline B^{\,\beta Z}$ and consequently
$x\notin\overline S^{\,\beta Z}$.  This proves $x \in X$, and so $D$ is not closed in $X$,
proving that $X$ is indeed $\mc A_{2.5}$-SP.

On the other hand, the family
$\{\{n\}\times P:n<\omega\}$ of open subsets of $X$ witnesses that $X$ is not $\mc A_2$-SP.
Indeed, the union of any finite selections from them  has no accumulation point in
$X$ by definition, i.e. it is closed in $X$.
\end{proof}

\bigskip

\section{Between $\mc A_{3}$-SP and $\mc A_{4}$-SP}

For any crowded space $X$ we let

\begin{align*}
 \mc A_{3.5}(X)&=\{\emptyset \ne F \subset X : F = \overline{D} \text{ for } D \text{ discrete }\}.
\end{align*}

Clearly, we then have  $$\mc A_{3}(X) \subset \mc A_{3.5}(X) \subset \mc A_{4}(X).$$
This, in turn, implies that $$\mc A_3\text{-SP}\Longrightarrow
 \mc A_{3.5}\text{-SP}\Longrightarrow
 \mc A_4\text{-SP}.$$

\begin{theorem}
Neither of the above two implications can be reversed.
\end{theorem}

\begin{proof}
First we note that our example $X_3$ in Theorem \ref{tm:separation}, which is $\mc A_4$-SP but not
$\mc A_3$-SP, is also $\mc A_{3.5}$-SP. This is an immediate consequence of the well-known facts that
any nowhere dense closed subset of  $\CC$ is contained in the closure of a discrete subset of $\CC$,
and that any non-empty clopen subset of $\CC$ is homeomorphic to $\CC$.

Now, we have to find an example that is $\mc A_4$-SP but not $\mc A_{3.5}$-SP.
For this we shall make use of the Stone space $K = Ult(\mathfrak B)$ of the complete Boolean algebra $\mathfrak B$  of Lebesgue measurable
subsets of $[0,1]$ modulo null sets.
$\lambda$ denotes this measure, and we also write $\lambda$ for the regular Borel probability
measure on $\mathfrak B$ induced by it.  For $b\in\mathfrak B^+$ we write
\[
   \widehat b=\{u\in K:b\in u\} \text{ and }
\lambda(\widehat b)=\lambda(b).
\]

In the following lemma, ``nowhere dense'' and ``meager'' always refer to
the topology of $K$.

\begin{lemma}\label{lm:measure-algebra-category}
The space $K$ is compact, crowded, zero-dimensional, and extremally
disconnected.  Moreover:
\begin{enumerate}[label=\upshape(\roman*), leftmargin=*]
\item if $F\subseteq K$  is closed and nowhere dense in $K$ then,
for every $\varepsilon>0$, it has a clopen
neighborhood of measure less than $\varepsilon$;
\item every meager subset of $K$ is nowhere dense in $K$.
\end{enumerate}
\end{lemma}

\begin{proof}
The asserted topological properties follow from the fact that $\mathfrak B$
is complete and atomless.  It is also CCC, and $\lambda$ is strictly
positive.

For (i), put
\[
 I=\{b\in\mathfrak B^+:\widehat b\subseteq K\setminus F\}.
\]
Since $K\setminus F$ is dense and the clopen sets $\widehat b$ form a base,
$\bigvee I=1$.  A maximal pairwise disjoint family $\mc C$ of nonzero members of
$I$ is countable and its join is $1$.  Finite
joins of its members still belong to $I$, and their measures tend to $1$.
Thus some $b\in I$ satisfies
$\lambda(b)>1-\varepsilon$, and $\widehat{1-b}$ is the required
neighborhood of $F$.  Since $\varepsilon>0$ was arbitrary, $\lambda(F)=0$.

For (ii), let $M = \bigcup_{n<\omega}F_n$, where every $F_n$ is
closed and nowhere dense.  Given 
$b\in\mathfrak B^+$, for every $n < \omega$ we may choose by (i)
$c_n\in\mathfrak B$ so that
\[
 F_n\subseteq\widehat{c_n}
 \quad\text{and}\quad
 \lambda(c_n)<2^{-n-2}\lambda(b).
\]
For $c=\bigvee_{n<\omega}c_n$ we have
$\lambda(c)<\lambda(b)$, so $b-c \ne 0$.  The non-empty clopen set
$\widehat{b-c}$ misses $M$,  hence $M$ is
nowhere dense.
\end{proof}

Put $E=K\times\CC$, and let $\pi:E\to K$ be the projection.

\begin{lemma}\label{lm:discrete-projection}
If $D\subseteq E$ is discrete, then
$\overline{\pi[D]}^{\,K}$ is nowhere dense in $K$.  
\end{lemma}

\begin{proof}
Fix a countable base $\mc B$ for $\CC$.  For every
$d=(x_d,t_d)\in D$, choose a rectangle $U_d\times B_d$ 
with $x_d \in U_d$ open in $K$ and $t_d \in B_d\in\mc B$ such that
\[
 (U_d\times B_d)\cap D=\{d\}.
\]
For each fixed $B\in\mc B$, the set
\[
 P_B=\{x_d:B_d=B\}
\]
is clearly discrete, and hence nowhere dense in $K$.  Thus
$\pi[D] = \bigcup \{P_B : B \in \mc B\}$ is meager and hence nowhere dense in $K$,
by (ii) of Lemma \ref{lm:measure-algebra-category}. 
\end{proof}

Let
$Z= \omega \times E = \bigoplus_{n<\omega}E_n$, where $E_n=\{n\}\times E$ for $n<\omega$,  
and let $\mc D$ be the family of all discrete
subsets of $Z$.  Define
\[
 X=\beta Z\setminus
   \bigcup_{D\in\mc D}
      \bigl(\overline D^{\,\beta Z}\cap Z^*\bigr).
\]
Clearly, then $\beta Z$, and hence $X$, is zero-dimensional; moreover, $Z$ is a dense open subspace of $X$.  

To show that $X$ is $\mc A_4$-SP,
let $\{U_j:j<\omega\}$ be pairwise disjoint non-empty open subsets of $X$.
If some $E_n$ meets infinitely many $U_j$, we may choose one point from each of the
corresponding open traces on $E_n$.  Compactness of $E_n$ shows that the set of these points
is not closed.  

Otherwise,  we can choose for all $j < \omega$ distinct
$m_j<\omega$, non-empty clopen sets $A_j\subseteq K$,
$B_j\in \mc B$, and points $t_j\in B_j$ such that
\[
 \{m_j\}\times(A_j\times B_j)\subseteq U_j.
\]
Put
\[
 S_j=\{m_j\}\times(A_j\times\{t_j\}),
 \qquad S=\bigcup_{j<\omega}S_j.
\]
Then each $S_j$ is closed and
nowhere dense in $X$.  On the clopen subsets of $S_j$, use the normalized
measure
\[
 \lambda_j\bigl(\{m_j\}\times(C\times\{t_j\})\bigr)
     =\frac{\lambda(C)}{\lambda(A_j)}
     \qquad(C\subseteq A_j\text{ clopen}),
\]
and put $\varepsilon_j=2^{-j-1}$.

Fix $D\in\mc D$.  For every $j$, let
\[
 C_{D,j}=\overline{D\cap E_{m_j}}^{\,E_{m_j}}.
\]
By Lemma~\ref{lm:discrete-projection}, $C_{D,j}\cap S_j$ has a relative
clopen neighborhood $V_{D,j}$ in $S_j$ such that
\[
 \lambda_j(V_{D,j})<\varepsilon_j.
\]
The compact sets $C_{D,j}$ and $S_j\setminus V_{D,j}$ are disjoint.
Zero-dimensionality of the compact space $E_{m_j}$ therefore gives a
clopen set $W_{D,j}\subseteq E_{m_j}$ such that
\[
 C_{D,j}\subseteq W_{D,j},
 \qquad W_{D,j}\cap S_j\subseteq V_{D,j}.
\]
On every summand not among the $E_{m_j}$, take the whole summand, and put
\[
 W_D=\bigcup_{j<\omega}W_{D,j}
       \ \cup\!\!\bigcup_{n\notin\{m_j:j<\omega\}}E_n.
\]
Then $W_D$ is clopen in $Z$ and contains $D$.  In particular,
$\overline{W_D}^{\,\beta Z}$ is clopen in $\beta Z$.

We claim that the following closed subsets of $\beta Z$ have the finite
intersection property:
\[
 Z^*,\qquad \overline S^{\,\beta Z},\qquad
 \beta Z\setminus\overline{W_D}^{\,\beta Z}
       \quad(D\in\mc D).
\tag{5.1}\label{eq:FIP-A4}
\]
Indeed, fix $D_1,\ldots,D_r\in\mc D$.  There is $k < \omega$ such that for all $j > k$,
\[
 \lambda_j\left(S_j\cap\bigcup_{i=1}^rW_{D_i}\right)
   <r\varepsilon_j<1
\]
Choose
\[
 x_j\in S_j\setminus\bigcup_{i=1}^rW_{D_i}
\]
for all $j > k$.  The set $H = \{x_j : j > k\}$ of the chosen points is closed and
non-compact in $Z$, hence
$\overline H^{\,\beta Z}\cap Z^*\ne\emptyset$.  As each $W_{D_i}$ is
clopen and $H\cap W_{D_i}=\emptyset$, we have
\[
 \emptyset \ne \overline H^{\,\beta Z}\cap Z^*
 \subseteq Z^*\cap\overline S^{\,\beta Z}
       \cap\bigcap_{i=1}^r
          \bigl(\beta Z\setminus\overline{W_{D_i}}^{\,\beta Z}\bigr).
\]
This proves the claim.

By compactness, choose a point in the intersection of all the sets in
\eqref{eq:FIP-A4}, and call it $p$.  For every $D\in\mc D$ we have
$D\subseteq W_D$, so
\[
 p\notin\overline{W_D}^{\,\beta Z}
 \quad\Longrightarrow\quad
 p\notin\overline D^{\,\beta Z}.
\]
Thus $p\in X$ by definition.  Moreover,
$p\in\overline S^{\,\beta Z}\cap Z^*$, so the set
$\bigcup \{S_j:j<\omega\}$ is not closed.  This shows that
$X$ is $\mc A_4$-SP.

Finally, the sequence of clopen sets $\{E_n:n<\omega\}$ witnesses that $X$
is not $\mc A_{3.5}$-SP.  Suppose that
\[
 F_n=\overline{D_n}^{\,X}\subseteq E_n
 \qquad(n<\omega),
\]
where every $D_n$ is discrete in $X$.  Then 
$D=\bigcup_{n<\omega}D_n$ is discrete in $Z$.  Consequently,
$\bigcup \{F_n:n<\omega\}$ is closed in $X$ by its definition.

\end{proof}

\section{A remaining problem}

The four spaces obtained from the general construction remove the continuum
hypothesis from the separation result of \cite{JuSoSz} at the cost of losing
countable tightness.  The following question remains open.

\begin{problem}
Can the six successive implications in the hierarchy of the
$\mc A_i$-SP properties be separated in ZFC by countably tight spaces?
In particular, is there in ZFC a countably tight pseudocompact Tychonoff
space which is not selectively pseudocompact?
\end{problem}

\section*{Declaration of Generative AI and AI-assisted technologies in the
writing process}

During the preparation of this work, the authors used ChatGPT to correct
grammatical and typographical errors and misprints, to assist in checking
mathematical arguments, and to improve the presentation of the manuscript.
In addition, the authors initially had an example under the continuum
hypothesis for the separation considered in Section~5, and ChatGPT pointed
them towards the ZFC construction presented there, using ideas supplied by
the authors. The authors subsequently worked out and verified the construction
and its proof. All AI-assisted content was reviewed and edited by the authors,
who take full responsibility for the contents of the publication.

\end{document}